\documentclass[11pt,reqno,letterpaper]{amsart}
\usepackage[T1]{fontenc}
\usepackage{lmodern}
\usepackage{amsmath,amssymb,amsthm}
\usepackage[letterpaper,textwidth=6.12in,textheight=8.8in,centering]{geometry}
\usepackage{microtype}

\usepackage{graphicx}
\usepackage{tikz}
\usepackage{placeins}
\usepackage{needspace}
\usepackage{xcolor}
\definecolor{linkink}{RGB}{17,65,120}
\usepackage[colorlinks=true,allcolors=linkink,bookmarksnumbered=true]{hyperref}
\hypersetup{
  pdftitle={Global H\textonesuperior\space regularity for the inviscid Obukhov model},
  pdfauthor={Mimi Dai and Xiaotong (Dawson) Yang},
  pdfsubject={Critical regularity and weak-strong uniqueness for the Obukhov dyadic model}
}

\numberwithin{equation}{section}
\newtheorem{Theorem}{Theorem}[section]
\newtheorem{Corollary}[Theorem]{Corollary}
\newtheorem{Proposition}[Theorem]{Proposition}
\newtheorem{Lemma}[Theorem]{Lemma}
\theoremstyle{remark}
\newtheorem*{Remark}{Remark}
\newcommand{\R}{\mathbb R}
\newcommand{\norm}[1]{\left\lVert#1\right\rVert}
\title[Global $H^1$ regularity for the Obukhov model]{Global $H^1$ regularity for the inviscid Obukhov model}

\author[Mimi Dai]{Mimi Dai}
\address{Department of Mathematics, Statistics, and Computer Science, University of Illinois Chicago, Chicago, IL 60607, USA}
\email{mdai@uic.edu}

\author[Xiaotong (Dawson) Yang]{Xiaotong (Dawson) Yang}
\address{Department of Mathematics, Statistics, and Computer Science, University of Illinois Chicago, Chicago, IL 60607, USA}
\email{xyang212@uic.edu}

\thanks{The authors acknowledge support from NSF grant DMS--2308208. M. Dai also acknowledges support from the Simons Foundation.}

\begin{document}

\begin{abstract}
We prove global $H^1$ regularity for the inviscid Obukhov dyadic
model, answering a question of Kiselev and Zlato\v{s} \cite{KiselevZlatos2005}. In particular, there is a unique solution in $C^1(\mathbb R;H^1)$ for every initial data in $H^1$, and this
solution conserves energy. The same conclusion holds in the little
Besov space $b^1_{2,\infty}$, and in $B^1_{2,q}$ for $0<q<\infty$. Moreover, we show that such solution is also unique among energy-admissible solutions with the same initial data.

\end{abstract}

\maketitle

\tableofcontents

\section{Introduction}

Dyadic models capture the evolution of a fluid by modes on
geometrically spaced frequency shells and retain essential nonlinear
interactions between neighboring shells. This setting allows us to
study the complicated energy cascade mechanisms of the underlying hydrodynamics. We refer to the survey of Cheskidov, Dai, and Friedlander
\cite{CheskidovDaiFriedlander2023} for the derivation of
these models and an account of their dynamics. Here we study the
inviscid model originating in Obukhov's work on atmospheric dynamics
\cite{Obukhov1971}.

Fix a shell ratio parameter $\lambda>1$. We consider $\{X_k(t)\}_{k\geq 0}$
satisfying the infinite ODE system of Obukhov type 
\begin{equation}\label{Obu}
 X_k'=\lambda^{k-1}X_{k-1}X_k-\lambda^k X_{k+1}^2,
 \qquad k\ge1,\qquad X_0=0,
\end{equation}
with $X_k(0)=X_k^0$. 
We point out that, in the absence of viscosity,  system \eqref{Obu} is equivalent to the Obukhov model studied in Cheskidov, Dai, and Palasek \cite{CheskidovDaiPalasek2026} by rescaling.

The energy balance across the $n$-th shell is given by
\[
 \frac12\frac{d}{dt}\sum_{k=1}^n X_k^2=-\lambda^n X_n X_{n+1}^2.
\]
Thus, energy flows toward higher frequencies if $X_n>0$ and toward lower frequencies if $X_n<0$.
In the Desnyansky--Novikov (DN) model \cite{DesnyanskyNovikov1974},
also studied as the scalar version of the Katz--Pavlovi\'c model
\cite{KatzPavlovic2005}, the flux is proportional to $X_n^2 X_{n+1}$,
so its direction is determined by the sign of $X_{n+1}$.

Katz and Pavlovi\'c \cite{KatzPavlovic2005} proved finite-time
blow-up for the inviscid DN model by taking advantage of the forward energy cascade mechanism. In the forward cascade model, positive forcing of the lowest shell sustains a stationary solution
with Kolmogorov scaling and a nonzero flux to arbitrarily high
frequencies \cite{CheskidovFriedlanderPavlovic2007}. Jeong and Li
\cite{JeongLi2015} studied the inviscid
mixed model with shell ratio parameter $\lambda=2$. For each $s>1/3$, they showed
that if the nonnegative coefficient of the Obukhov term is
sufficiently small relative to that of the forward term, then the
squared $H^s$ norm fails to be locally integrable on $[0,\infty)$
for every nonzero nonnegative initial data.

In the Obukhov model, once $X_k$ becomes nonpositive, it remains
so (see \eqref{sign} below). From then on, no energy can flow from
shell $k$ to shell $k+1$. This observation allows us to rule out a
cascade to arbitrarily high frequencies in finite time.

\subsection{Function spaces}
The flux across shell $k$ contains the factor $\lambda^k X_k$.
We therefore set
\[
 u_k=\lambda^k X_k,\qquad b_k=u_k(0)=\lambda^k X_k^0,\qquad
 a=\lambda^{-2}\in(0,1).
\]
This normalization preserves the sign of each shell and removes
the dependence of the coefficients on $k$. It follows from
\eqref{Obu} that
\begin{equation}\label{normalized}
 u_k'=u_{k-1}u_k-a u_{k+1}^2,\qquad k\ge1,\qquad u_0=0.
\end{equation}

For $s\in\R$ and $0<q\le\infty$ we define the dyadic Besov spaces
\[
 B^s_{2,q}=\{X=(X_k)_{k\ge1}:\norm{X}_{B^s_{2,q}}<\infty\},
 \qquad
 \norm{X}_{B^s_{2,q}}=\norm{(\lambda^{sk}X_k)_{k\ge1}}_{\ell^q}.
\]
Note $H^s=B^s_{2,2}$. We abbreviate $\norm{X}_{\ell^2}=\norm{X}_2$.
For $0<q<1$,  $\norm{X}_{B^s_{2,q}}$ is a quasi-norm. The little Besov
space
\[
 b^s_{2,\infty}=\{X:\lambda^{sk}X_k\to0\}
\]
is the closure of the finitely supported sequences in $B^s_{2,\infty}$,
since the error in truncating after shell $m$ is
$\sup_{k>m}\lambda^{sk}|X_k|$. We equip $b^s_{2,\infty}$ with the same norm of $B^s_{2,\infty}$.

Let $c_0$ be the space of real sequences tending to zero, equipped
with the supremum norm. At $s=1$ we have
\[
 X\in b^1_{2,\infty}\ \Longleftrightarrow\ u\in c_0,\qquad
 \norm{X}_{B^1_{2,q}}=\norm{u}_{\ell^q},\qquad 0<q\le\infty.
\]
In particular,
\[
 \norm{X}_{H^1}^2=\sum_{k\ge1}u_k^2,\qquad
 \norm{X}_2^2=\sum_{k\ge1}a^k u_k^2 .
\]

The inclusions
\[
 B^1_{2,q}\subsetneq b^1_{2,\infty}\subsetneq B^1_{2,\infty},
 \qquad 0<q<\infty,
\]
hold and correspond to $\ell^q\subsetneq c_0\subsetneq\ell^\infty$.
The inclusions are strict, for example,
\[
 \left(\frac{\lambda^{-k}}{\log(k+1)}\right)_{k\ge1}
 \in b^1_{2,\infty}\setminus\bigcup_{0<q<\infty} B^1_{2,q},
 \qquad
 (\lambda^{-k})_{k\ge1}\in B^1_{2,\infty}\setminus b^1_{2,\infty}.
\]

\subsection{Main results}

For system~\eqref{Obu}, Kiselev and Zlato\v{s} \cite[Theorem~1.2]{KiselevZlatos2005}
proved global regularity for $H^s$ data with $s > 1$ and asked
whether it extends to $s = 1$.
Cheskidov, Dai, and Palasek constructed finite-time blow-up from some data in $H^r$ with $r < 1$ and restated the
endpoint question \cite[Corollary~1.8 and Remark~1.9(iv)]{CheskidovDaiPalasek2026}.
Our first main result Theorem~\ref{main} proves global regularity in $b^1_{2,\infty}$. We then show that the solution preserves the $\ell^q$ summability for every $0<q<\infty$ in Corollary~\ref{finite-q}, and hence global regularity holds in $B^1_{2,q}$ as well. In particular for $q=2$, we answer the question of Kiselev and Zlato\v{s} in the affirmative. 

\begin{Theorem}\label{main}
Let $X^0\in b^1_{2,\infty}$ be real.
Then \eqref{Obu} has a unique solution
$X\in C^1(\R;b^1_{2,\infty})$ with $X(0)=X^0$. 
\end{Theorem}
Note the obtained solution conserves energy 
\[
 \norm{X(t)}_2^2=\norm{X^0}_2^2,\qquad t\in\R.
\]

\begin{Corollary}\label{finite-q}
Let $X^0\in B^1_{2,q}$ be real with $0<q<\infty$.
Then \eqref{Obu} has a unique solution
$X\in C^1(\R;B^1_{2,q})$ with $X(0)=X^0$. 
In particular, $X\in C^1(\R;H^1)$ for $X^0\in H^1$.
\end{Corollary}

For $0<q<1$ we understand $C^1$ to mean that $X$ and $X'$ are
continuous in $B^1_{2,q}$ and that
\[
 \lim_{h\to0}
 \norm{\frac{X(t+h)-X(t)}h-X'(t)}_{B^1_{2,q}}=0,\qquad t\in\R .
\]

As mentioned earlier, only positive shell can transfer energy to higher shells.
In the case $q=\infty$, we can therefore impose the decay condition on the positive part alone to ensure global regularity as following.

\begin{Corollary}\label{one-sided}
For real initial data $X^0\in B^1_{2,\infty}$, suppose that
\[
 \lambda^k(X_k^0)^+\to0,\qquad x^+=\max\{x,0\}.
\]
Then \eqref{Obu} has a unique solution
$X\in C^1([0,\infty);B^1_{2,\infty})$ with $X(0)=X^0$, and
$\norm{X(t)}_2=\norm{X^0}_2$ for $t\ge0$.
\end{Corollary}

The data $X^0=(\lambda^{-k})_{k\ge1}$ lies outside the scope of
Corollary~\ref{one-sided}, since $b_k=1$ for every $k$. The next
result shows that whenever $b_k$ converges, the condition
$b_k^+\to0$ is also necessary for global forward existence in
$B^1_{2,\infty}$.

\begin{Corollary}\label{tail-limit}
Let $X^0\in B^1_{2,\infty}$ be real and suppose that
$\ell=\lim_{k\to\infty}\lambda^k X_k^0$ exists. The maximal forward
$B^1_{2,\infty}$ lifespan $T_*$ of the solution $X(t)$ satisfies
\[
 T_*=\infty\quad\Longleftrightarrow\quad \ell\le0 .
\]
If $\ell>0$, then $T_*\le[(1-\lambda^{-2})\ell]^{-1}$.
\end{Corollary}

The case $\ell\le0$ follows from Corollary~\ref{one-sided}. For
$\ell>0$, the limiting amplitude satisfies a Riccati equation,
as observed by Cheskidov, Dai, and Palasek
\cite[Remark~1.9(iv)]{CheskidovDaiPalasek2026} in the opposite sign
convention. In particular, the data above has finite forward
lifespan in $B^1_{2,\infty}$.

\medskip
\noindent\textbf{Weak--strong uniqueness.}
We next ask whether the solution obtained above is unique among solutions
with only an energy estimate. Fix $T>0$. By an \emph{energy-class
solution} on $[0,T]$ we mean a weakly continuous map
$Y\colon[0,T]\to\ell^2$ with $Y_0=0$ such that
\[
 Y_k(t)=Y_k(0)+\int_0^t
 \bigl(\lambda^{k-1}Y_{k-1}(s)Y_k(s)-\lambda^kY_{k+1}(s)^2\bigr)\,ds, \quad \forall k\ge1.
\]
Here weak continuity means that $t\mapsto\langle Y(t),\phi\rangle$
is continuous for every $\phi\in\ell^2$. 
For weakly continuous $Y$, the integral formulation is equivalent
to the distributional shell equations with the given initial data.

We call $Y$ an energy-class solution if $Y\in C_w([0,T];\ell^2)$ satisfies the integral equations above. 
An energy-class solution $Y$ is said to be energy-admissible if
\[
 \norm{Y(t)}_2^2\le\norm{Y(0)}_2^2,\qquad 0\le t\le T .
\]

\begin{Theorem}\label{energy-uniqueness}
Let $X$ and $Y$ be real energy-class solutions on $[0,T]$.
Suppose that $Y$ is energy-admissible and 
\[
 K_X(t):=\sup_{k\ge1}\lambda^k|X_k(t)|\in L^1(0,T).
\]
Then $X$ conserves energy and
\[
 \norm{Y(t)-X(t)}_2^2
 \le \norm{Y(0)-X(0)}_2^2
 \exp\left(2(1+\lambda^{-1})\int_0^t K_X(s)\,ds\right), \quad t\in[0,T].
\]
In particular, the solutions in
Theorem~\ref{main} and Corollaries~\ref{finite-q} and~\ref{one-sided}
are unique on $[0,T]$ among energy-admissible solutions with the same initial data.
\end{Theorem}

\begin{Remark}
Without the energy inequality, uniqueness fails even for zero initial
data. To see this, let $Y$ be the negative of the solution constructed
by Cheskidov, Dai, and Palasek
\cite[Theorem~1.7]{CheskidovDaiPalasek2026} for $\alpha=1$. In our
sign convention $Y$ solves \eqref{Obu} and satisfies
\[
 Y(0)=0,\qquad \norm{Y(t)}_2=1,\qquad t>0 .
\]
Continuity at zero extends the integral equations
to $t=0$. Approximating an arbitrary $\ell^2$ test sequence by
finitely supported ones and using the uniform energy estimate, we
obtain weak continuity on $[0,T]$. On the other hand, as $t\to0$ we have for any
fixed $m$,
\[
 \sum_{k=1}^m Y_k(t)^2\to0,\qquad
 \sum_{k>m}Y_k(t)^2\to1 .
\]
Thus $Y$ is an energy-class solution, but it is neither strongly
continuous in $\ell^2$ at zero nor energy-admissible. The energy
inequality would force every solution with zero data to vanish.
\end{Remark}

\subsection{Comparison to the subcritical case}
In view of the global regularity result in $H^s$ for $s>1$ \cite{KiselevZlatos2005}, the finite-time blowup phenomenon in $H^s$ for $s<1$ \cite{CheskidovDaiPalasek2026}, and the global regularity in $H^1$ proved in Corollary \ref{finite-q} above, we refer $H^1$ critical for the inviscid Obukhov model \eqref{Obu}. Correspondingly, $H^s$ is referred subcritical and supercritical respectively for $s>1$ and $s<1$.

Our proof of global regularity builds on the dynamical analysis of Kiselev and
Zlato\v{s} \cite{KiselevZlatos2005} in the subcritical case $s>1$. 
For $s>1$ the initial data decay exponentially,
\begin{equation}\label{Hs}
 |u_k(0)|\le\lambda^{-(s-1)k}\norm{X^0}_{H^s}.
\end{equation}
Under the assumption of finite-time blow-up, Kiselev and Zlato\v{s}
show that the amplitudes of sufficiently high shells
reach a fixed positive level in order. When $u_k$ first reaches
this level, $u_{k+1}$ is still exponentially small in $k$. Hence
$\log u_{k+1}$ must increase by at least $ck$ before $u_{k+1}$
reaches the same level, for some $c>0$ independent of $k$.
In proving the key Lemma~5.2, they assume for contradiction that
$X_{j-1}(r_j)>0$ for large $j$. If the transfer
estimate (5.24) failed, the linear gain would imply
$X_k(t)\ge c_1 k X_{k-1}(t)>0$ for some $t$ between the first
hitting time of $u_k$ and their intermediate time $r_j$.
Let $E$ be the energy in shells $\ell\ge k-1$ at the first hit.
This tail energy is nondecreasing up to $r_j$, and the energy above
$k$ at $t$ is exponentially small relative to $E$. Thus
$X_k(t)^2\ge(1-Ck^{-2})E$, and (5.24) holds at $r_j$.
The $O(k^{-2})$ losses and those proportional to interval lengths
are summable, so iteration preserves a positive fraction of the amplitude
\cite[Eqs.~(5.20)--(5.27)]{KiselevZlatos2005}.

For $s=1$, the factor $\lambda^{-(s-1)k}=1$ in \eqref{Hs}.
Although square summability still implies $u_k(0)\to0$, it gives
no exponential rate of decay. For example,
\[
 X_k^0=\frac{1}{k\lambda^k},\qquad
 \norm{X^0}_{H^1}^2=\sum_{k\ge1}\frac1{k^2}<\infty,\qquad
 \log\frac1{u_k(0)}=\log k .
\]
For these data the same argument gives a lower estimate of order
$\log k$ in place of $ck$. An estimate of order $(\log k)^{-2}$ on the
relative losses would no longer guarantee summability.

To overcome this obstacle in the $s=1$ case, our proof requires only that the logarithmic gain tend to infinity.
Depending on the sign of the incoming flux, we either obtain uniform
attenuation or show that $X_k$ reaches the value that $X_{k-1}$ had
at the beginning of the interval. In the latter case the subsequent
loss is bounded by a constant times the length of the interval.

It is worthwhile to mention that, for an energy-supercritical viscous Obukhov model, Palasek
\cite{Palasek2025} constructed two distinct Leray--Hopf solutions
with the same initial data of critical regularity.

\subsection{Outline of the proof}
We follow the trajectories of two adjacent shells in the phase plane using a dynamical approach.
Barbato, Morandin, and Romito
\cite{BarbatoMorandinRomito2011}
also studied pairs of trajectories in the viscous DN
model. For frequencies $2^j$ and interaction coefficients
$2^{\beta j}$, $2<\beta\le5/2$, they combined a viscosity-independent
invariant region with viscous smoothing to prove regularity for
nonnegative finite-energy data. In the inviscid Obukhov model the
shells may have either sign. We apply the polar angle of
$(u_{k-1},\sqrt a\,u_k)$ to estimate the time integral of $u_k$ while
the neighboring amplitudes have prescribed signs.

\emph{First hitting times.}
Suppose the solution of \eqref{normalized} with $b\in c_0$ has finite
maximal forward lifespan $T$. Then $\norm{u(t)}_\infty$ is unbounded
on $[0,T)$, although energy conservation gives a uniform estimate for each fixed shell.
The tail energies satisfy
\[
 E_k(t)=\sum_{j\ge k}a^{j-k}u_j(t)^2,\qquad
 E_k'(t)=2u_{k-1}(t)u_k(t)^2 .
\]
Since $\sup_k E_k(0)<\infty$, a uniform upper estimate for the positive
amplitudes would imply an upper estimate for $E_k$ by Gr\"onwall's inequality.
Thus $u_k$ must exceed $1$ for arbitrarily large $k$. In fact, for
every sufficiently large $k$ there is a first time $t_k$ at which
$u_k=1$. Moreover, $t_k\to T$ and $0<u_{k+1}(t_k)\le e^T b_{k+1}$
(Lemmas~\ref{high-shell-growth} and~\ref{activation}). Integrating
$(\log u_{k+1})'\le u_k$ yields
\[
 \int_{t_k}^{t_{k+1}} u_k(t)\,dt
 \ge -\log u_{k+1}(t_k)\ge L_k,
 \qquad L_k=\log(1/b_{k+1})-T\to\infty .
\]
We call this integral the \emph{action} of shell $k$ on the interval $[t_k, t_{k+1}]$.
Lemma~\ref{amplitude} shows that the predecessor amplitudes
$A_k=u_{k-1}(t_k)$ tend to infinity along the full sequence.

\emph{The sign dichotomy.}
At $t_k$ the sign of the flux into shells $k-1$ and higher is
determined by $u_{k-2}(t_k)$, since $E_{k-1}'(t_k)=2u_{k-2}(t_k)A_k^2$.
Suppose $u_{k-2}(t_k)\le0$ and $u_{k-1}(t_{k+1})>0$. By persistence
of signs, $u_{k-2}\le0$ and $u_{k-1}>0$ throughout $[t_k,t_{k+1}]$.
For large $k$ the polar angle $\vartheta$ of $(u_{k-1},\sqrt a\,u_k)$
then satisfies $\vartheta'\ge\sqrt a\,u_k-a$. Since the vector
remains in the first quadrant, Lemma~\ref{angle-estimate} shows
\[
 \int_{t_k}^{t_{k+1}}u_k(t)\,dt
 \le\frac{\pi}{2\sqrt a}+\sqrt a\,(t_{k+1}-t_k).
\]
This contradicts $L_k\to\infty$. Thus nonpositivity propagates
from one hitting time to the next. By Lemma~\ref{dichotomy}, there
are only two possibilities as following.

\emph{Nonpositive case.}
Suppose $u_{k-2}(t_k)\le0$ for large $k$. Fix $K$ sufficiently
large and choose $m\ge K$ such that $A_m=\min_{n\ge K}A_n$.
Such an $m$ exists because $A_n\to\infty$. Since $E_{m-1}$ is
nonincreasing after $t_m$, we have $A_{m+2}\le2A_m/a$. At time
$t_{m+2}$, $u_{m+1}=A_{m+2}$ is large, while higher amplitudes
are at most $1$. Lemma~\ref{attenuation} then shows
\[
 A_{m+3}\le\frac a4 A_{m+2}\le\frac12 A_m,
\]
contradicting minimality (Proposition~\ref{nonpositive}).

\emph{Positive case.}
Suppose $u_{k-2}(t_k)>0$ for large $k$. Applying this condition
at $k+1$ and using persistence of signs, we find that $u_{k-1}>0$
up to $t_{k+1}$. Until the action of shell $k$ reaches $L_k/2$,
the angle estimate ensures that $u_{k-2}>0$, while $u_{k+1}$ remains
exponentially small in $L_k$. The energy of the pair is then large
enough for $u_k$ to reach $\lambda A_k$ at a time $q_k$ satisfying
\[
 X_k(q_k)=X_{k-1}(t_k),\qquad
 \int_{t_k}^{q_k}u_k(t)\,dt\le \frac{\pi}{\sqrt a}
 \qquad\text{(Lemma~\ref{transfer1})}.
\]

Since $u_k'\ge-a$ on the interval, we have
\[
 A_{k+1}\ge\lambda A_k-a(t_{k+1}-t_k).
\]
We can iterate this
inequality to obtain $u_k(t)\ge c\lambda^k$ on $[q_k,t_{k+1}]$,
with $c>0$ independent of $k$. The energy estimate now implies
$u_{k-2}\le \mu u_k$ there for a fixed $\mu$. Consequently
\[
 (u_{k-1}-\mu u_k)'\le -a u_k^2+\mu a .
\]
By energy conservation, $u_{k-1}-\mu u_k$ is $O(\lambda^k)$ at
both endpoints. Using $u_k\ge c\lambda^k$ gives a
uniform estimate on the remaining action. Yet the same integral is
at least $L_k-\pi/\sqrt a\to\infty$, a contradiction
(Proposition~\ref{positive}).

This provides an outline of proving global forward existence in $c_0$. In
Section~\ref{sec:conclusions} we use time reversal to complete the
proof of Theorem~\ref{main} and then prove the remaining results
stated in the introduction.

\section{First hitting times and the sign dichotomy}\label{sec:hits}
Throughout Sections~\ref{sec:hits}--\ref{sec:positive} we work with \eqref{normalized}. We first show that a finite lifespan
would force large positive amplitudes at arbitrarily high
frequencies, even though no sign condition is imposed on the data.

\begin{Lemma}\label{high-shell-growth}
Let $u$ be the maximal forward $c_0$ solution of \eqref{normalized}
with $u(0)=b$. If $T=T_*(b)<\infty$, then for each integer $K\ge1$
there are $j\ge K$ and $t\in[0,T)$ such that $u_j(t)>1$.
\end{Lemma}

\begin{proof}
We take $\mathcal X=c_0$ or $\ell^\infty$. Let $F$ denote the vector field in
\eqref{normalized}. Then $u'=F(u)$, where
\[
 F_k(u)=u_{k-1}u_k-a u_{k+1}^2,\qquad k\ge1,\qquad u_0=0 .
\]
Both products tend to zero when $u\in c_0$. Thus $F$ maps $\mathcal X$
into itself, and it follows
\begin{equation}\label{local-bounds}
 \begin{aligned}
  \norm{F(u)}_\infty &\le (1+a)\norm{u}_\infty^2,\\
  \norm{F(u)-F(v)}_\infty
  &\le(1+a)(\norm{u}_\infty+\norm{v}_\infty)\norm{u-v}_\infty .
 \end{aligned}
\end{equation}
The local existence theorem for ordinary differential equations in
Banach spaces gives a unique maximal solution
$u\in C^1([0,T_*);\mathcal X)$ for each $b\in\mathcal X$.
Any continuous $\mathcal X$-valued solution of the shell equations
satisfies the same integral equation, since $F(u)$ is continuous.

If $T_*<\infty$ and $\norm{u(t)}_\infty\le R$ for $t<T_*$,
then \eqref{local-bounds} implies
\[
 \norm{u(t)-u(s)}_\infty\le(1+a)R^2(t-s),\qquad 0\le s\le t<T_*.
\]
By completeness, $u(t)$ has a limit in $\mathcal X$ as $t\to T_*$.
Solving the equation with this limit as initial data would extend
$u$ past $T_*$. Thus a finite lifespan forces
$\sup_{t<T_*}\norm{u(t)}_\infty=\infty$.

Next we analyze the tail energies.
For $1\le m\le n$, let $E_{m,n}$ and $E_m$ denote the truncated and full tail energies
\[
 E_{m,n}(t)=\sum_{j=m}^n a^{j-m}u_j(t)^2,\qquad
 E_m(t)=\sum_{j\ge m}a^{j-m}u_j(t)^2 .
\]
In the derivative of $E_{m,n}$ the interior fluxes cancel, giving
\begin{equation}\label{block-flux}
 \tfrac12 E_{m,n}'=u_{m-1}u_m^2-a^{n-m+1}u_nu_{n+1}^2 .
\end{equation}
Fix $S<T_*$ and let $R_S=\max_{0\le t\le S}\norm{u(t)}_\infty$.
We have uniformly on $[0,S]$,
\[
 0\le E_m-E_{m,n}\le\frac{a^{n-m+1}R_S^2}{1-a},\qquad
 a^{n-m+1}|u_nu_{n+1}^2|\le a^{n-m+1}R_S^3 .
\]
For fixed $m$, the right-hand sides of both estimates tend to zero as $n\to\infty$. We
therefore integrate \eqref{block-flux} and pass to the limit.
Since $u_0=0$, the incoming flux vanishes for $m=1$. Then
\begin{equation}\label{flux}
 E_m'=2u_{m-1}u_m^2,\qquad
 aE_1(t)=\sum_{j\ge1}a^j u_j(t)^2=\norm{X^0}_2^2 .
\end{equation}
In particular, each fixed shell satisfies the uniform estimate
\begin{equation}\label{coordinate}
 |u_j(t)|\le \norm{X^0}_2 a^{-j/2}=\norm{X^0}_2\lambda^j .
\end{equation}

Let $M(t)=\sup_{j\ge1}u_j(t)^+$. Since $E_m'\le2M E_m$ by
\eqref{flux}, Gr\"onwall's inequality gives
\[
 |u_m(t)|^2\le E_m(t)
 \le E_m(0)\exp\left(2\int_0^t M(s)\,ds\right).
\]
Using $E_m(0)\le\norm{b}_\infty^2/(1-a)$ and taking the supremum
over $m$, we obtain
\begin{equation}\label{norm}
 \norm{u(t)}_\infty\le\frac{\norm{b}_\infty}{\sqrt{1-a}}
 \exp\left(\int_0^t M(s)\,ds\right).
\end{equation}

Now let $b\in c_0$ and $T=T_*(b)<\infty$. The continuation criterion
and \eqref{norm} imply $\int_0^T M(t)\,dt=\infty$. If $u_j(t)\le1$
for every $j\ge K$ and $t<T$, then \eqref{coordinate} would give
$M(t)\le\max\{1,\norm{X^0}_2\lambda^{K-1}\}$ on $[0,T)$, a contradiction.
\end{proof}

\medskip
\noindent\textbf{Persistence of signs.}
For a solution in $c_0$ or $\ell^\infty$, it follows from
\eqref{normalized} that for $0\le s\le t<T_*$,
\begin{equation}\label{sign}
 u_j(t)=e^{\int_s^t u_{j-1}(\xi)\,d\xi}
 \left[u_j(s)-a\int_s^t e^{-\int_s^r u_{j-1}(\xi)\,d\xi}
 u_{j+1}(r)^2\,dr\right].
\end{equation}
The term in the bracket is nonincreasing in $t$ and the exponential is positive.
Thus nonpositivity persists forward in time, and positivity persists
backward. More precisely,
\[
 \begin{aligned}
 u_j(s)\le0 &\ \to\ u_j(t)\le0, &
 u_j(s)<0 &\ \to\ u_j(t)<0,\\
 u_j(t)>0 &\ \to\ u_j(s)>0, &
 u_j(t)\ge0 &\ \to\ u_j(s)\ge0 .
 \end{aligned}
\]
The same statements hold for $X_j=\lambda^{-j}u_j$.

\medskip
\noindent\textbf{Standing assumption.}
For the rest of the contradiction argument in
Sections~\ref{sec:hits}--\ref{sec:positive}, suppose that
$b\in c_0$ and $T=T_*(b)<\infty$. The angle and attenuation
estimates are independent of this
assumption. We first show that sufficiently high shells reach
$1$ in order. In particular, the assumption of finite lifespan
forces $b_k>0$ for sufficiently large $k$.

\begin{Lemma}\label{activation}
There exists $K\ge4$ such that for every $k\ge K$, $b_k>0$ and the
first hitting time
\[
 t_k=\min\{t\in[0,T):u_k(t)=1\}
\]
exists. These times satisfy $0<t_k<t_{k+1}<T$ and $t_k\to T$.
In particular,
\[
 t_{k+1}-t_k\to0,\qquad
 \sum_{k\ge K}(t_{k+1}-t_k)=T-t_K.
\]
For these indices set
\[
 A_k=u_{k-1}(t_k),\qquad L_k=\log(1/b_{k+1})-T .
\]
Then $A_k>0$ and $L_k\to\infty$. Moreover,
\begin{equation}\label{tail}
 \begin{aligned}
  &0<u_j(t_k)\le e^T b_j, && j>k,\\
  &u_k(t)>0,\quad 0<u_{k+1}(t)\le1, && t_k\le t\le t_{k+1},\\
  &0<u_j(t)\le e^T b_j, && j\ge k+2,\quad t_k\le t\le t_{k+1},
 \end{aligned}
\end{equation}
and
\begin{equation}\label{action}
 \int_{t_k}^{t_{k+1}}u_k(t)\,dt\ge L_k,\qquad u_{k+1}(t_k)\le e^{-L_k}.
\end{equation}
\end{Lemma}

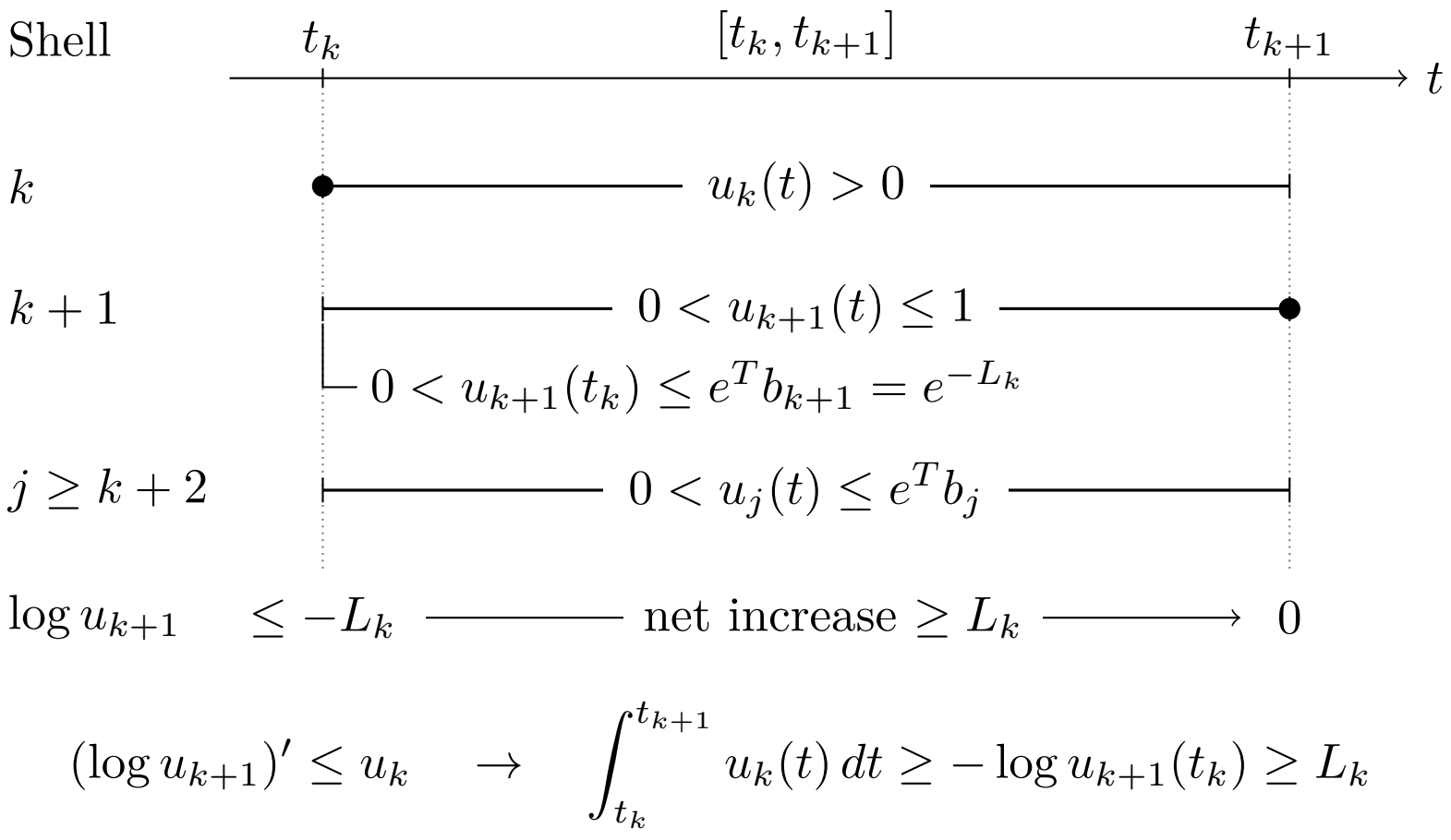
\begin{figure}[!ht]
\centering
\begin{tikzpicture}[x=1pt,y=1pt,font=\small]
  \node[anchor=west] at (0,8) {Shell};
  \node[above] at (68,0) {$t_k$};
  \node[above] at (265,0) {$t_{k+1}$};
  \node[above] at (166.5,0) {$[t_k,t_{k+1}]$};
  \draw[->] (49,0) -- (289,0) node[right] {$t$};
  \foreach \x in {68,265}{
    \draw (\x,2) -- (\x,-2);
    \draw[densely dotted,opacity=.5] (\x,-3) -- (\x,-84);
  }

  \foreach \y in {-22,-47,-84}{
    \draw[line width=.6pt] (68,\y) -- (265,\y);
    \foreach \x in {68,265}{\draw (\x,\y-2.5) -- (\x,\y+2.5);}
  }
  \node[anchor=west] at (0,-22) {$k$};
  \node[anchor=west] at (0,-47) {$k+1$};
  \node[anchor=west] at (0,-84) {$j\ge k+2$};
  \node[fill=white,inner xsep=5pt] at (166.5,-22) {$u_k(t)>0$};
  \node[fill=white,inner xsep=5pt] at (166.5,-47) {$0<u_{k+1}(t)\le1$};
  \node[fill=white,inner xsep=5pt] at (166.5,-84) {$0<u_j(t)\le e^T b_j$};

  \fill (68,-22) circle (2.2pt);
  \fill (265,-47) circle (2.2pt);
  \draw (68,-50) -- (68,-63) -- (75,-63);
  \node[anchor=west,inner xsep=2.5pt] at (75,-63)
    {$0<u_{k+1}(t_k)\le e^T b_{k+1}=e^{-L_k}$};

  \foreach \x in {68,265}{
    \draw[densely dotted,opacity=.5] (\x,-87) -- (\x,-101);
  }
  \node[anchor=west] at (0,-110) {$\log u_{k+1}$};
  \node at (68,-110) {$\le -L_k$};
  \node at (265,-110) {$0$};
  \draw[->] (89,-110) -- (255,-110)
    node[midway,fill=white,inner xsep=4pt] {net increase $\ge L_k$};
  \node at (149,-140) {
    $\displaystyle
      (\log u_{k+1})'\le u_k \quad\to\quad
      \int_{t_k}^{t_{k+1}}u_k(t)\,dt \ge -\log u_{k+1}(t_k)\ge L_k
    $};
\end{tikzpicture}
\caption{The dots mark the first times at which $u_k$ and $u_{k+1}$
reach $1$. At $t_k$ we have $0<u_j(t_k)\le e^T b_j$ for every $j>k$.
The net increase in $\log u_{k+1}$ between the two times is therefore
at least $L_k$, which implies \eqref{action}.}
\label{fig:activation-timeline}
\end{figure}

\begin{proof}
\emph{Ordering of the hitting times.}
Since $b\in c_0$, choose $K\ge4$ such that
\[
 e^T\sup_{j\ge K} b_j^+<1 .
\]
Thus $b_j<1$ for $j\ge K$. Suppose $j\ge K+1$ and $u_j$ reaches
$1$ for the first time at $t_j$. Then $t_j>0$, and \eqref{sign}
implies that $u_j>0$ on $[0,t_j]$. If $u_{j-1}\le1$ on this
interval, then $u_j'\le u_j$ there and hence
\[
 1=u_j(t_j)\le e^{t_j}b_j\le e^T b_j<1 .
\]
Thus $u_{j-1}$ exceeds $1$ by time $t_j$. Since $b_{j-1}<1$,
continuity implies $0<t_{j-1}<t_j$. Now fix any $k\ge K$. By
Lemma~\ref{high-shell-growth}, there is some $j>k$ for which $u_j$
exceeds $1$ before $T$. Applying the preceding argument successively
to shells $j,j-1,\ldots,k+1$, we obtain
\[
 0<t_k<t_{k+1}<\cdots<t_j<T .
\]
This proves existence and strict ordering for every $k\ge K$.
Applying \eqref{sign} backward from $u_k(t_k)=1$ implies $b_k>0$.

\emph{Accumulation at the maximal time.}
Let $\tau=\lim_{k\to\infty}t_k\le T$. If $\tau<T$, then
$u(\tau)\in c_0$ and $u$ is continuous at $\tau$ in the supremum
norm. Thus
\[
 1=|u_k(t_k)|\le\norm{u(t_k)-u(\tau)}_\infty+|u_k(\tau)|
 \to0 .
\]
Hence $t_k\to T$. The assertions follow immediately.

\emph{Estimates between successive hitting times.}
Since $t_k<t_{k+1}$, it follows from \eqref{sign} that $u_{k+1}(t_k)>0$.
Moreover, $u_k$ reaches $1$ from below at $t_k$, so
$u_k'(t_k)\ge0$. Thus
\[
 0\le u_k'(t_k)=A_k-a u_{k+1}(t_k)^2,\qquad
 A_k\ge a u_{k+1}(t_k)^2>0 .
\]
The same argument at $k+1$ gives $u_k(t_{k+1})=A_{k+1}>0$. By
\eqref{sign}, both $u_k$ and $u_{k+1}$ are positive on
$[t_k,t_{k+1}]$, and $u_{k+1}\le1$ by the definition of $t_{k+1}$.

For $j\ge K+1$ and $0\le t\le t_{j-1}$ we have $u_j>0$ and
$u_{j-1}\le1$. Thus $u_j'\le u_j$ and
\[
 0<u_j(t)\le e^t b_j\le e^T b_j .
\]
For $j>k$ this applies at $t_k$, and for $j\ge k+2$ it applies
throughout $[t_k,t_{k+1}]$, which proves \eqref{tail}. In particular,
\[
 0<u_{k+1}(t_k)\le e^T b_{k+1}=e^{-L_k},
 \qquad L_k\to\infty ,
\]
since $b_{k+1}>0$ and $b_{k+1}\to0$.

Finally, we have
\[
 (\log u_{k+1})'=u_k-a\frac{u_{k+2}^2}{u_{k+1}}\le u_k, \quad \mbox{on} \quad [t_k,t_{k+1}].
\]
In view of $u_{k+1}(t_{k+1})=1$ we obtain the estimate illustrated in Figure~\ref{fig:activation-timeline},
\[
 \int_{t_k}^{t_{k+1}}u_k(t)\,dt
 \ge-\log u_{k+1}(t_k)\ge L_k . \qedhere
\]
\end{proof}

\begin{Lemma}\label{amplitude}
We have $A_k=u_{k-1}(t_k)\to\infty$ as $k\to\infty$.
\end{Lemma}

\begin{proof}
By Lemma~\ref{activation} the average amplitude of shell $j$ satisfies
\[
 \frac{1}{t_{j+1}-t_j}\int_{t_j}^{t_{j+1}}u_j(t)\,dt
 \ge\frac{L_j}{t_{j+1}-t_j}\to\infty .
\]
To estimate $A_k$ from below, we apply this inequality on one of the two
intervals adjacent to $t_k$, depending on the sign of $u_{k-2}(t_k)$.
Take $k$ large enough that Lemma~\ref{activation} applies at both
$k-1$ and $k$.

\emph{Case $u_{k-2}(t_k)\ge0$.}
By \eqref{sign} and \eqref{tail}, we have $u_{k-2}\ge0$,
$u_{k-1}>0$, and $0<u_k\le1$ on $[t_{k-1},t_k]$. Hence
$u_{k-1}'=u_{k-2}u_{k-1}-a u_k^2\ge-a$.
For $t_{k-1}\le t\le t_k$,
\[
\begin{aligned}
A_k-u_{k-1}(t)
 & = \int_t^{t_k} u_{k-1}'(s)\,ds \ge -a(t_k-t), \\
L_{k-1} & \le \int_{t_{k-1}}^{t_k}u_{k-1}(t)\,dt   \le A_k\,(t_k-t_{k-1})+\frac a2(t_k-t_{k-1})^2.
\end{aligned}
\]
Therefore
\begin{equation}\label{amplitude-positive}
 A_k\ge \frac{L_{k-1}}{t_k-t_{k-1}}-\frac a2(t_k-t_{k-1}).
\end{equation}

\emph{Case $u_{k-2}(t_k)<0$.}
By \eqref{sign}, $u_{k-2}$ remains negative after $t_k$. Thus
$E_{k-1}'=2u_{k-2}u_{k-1}^2\le0$ by \eqref{flux}. At $t_k$ we
have $u_k=1$ and $0<u_j<1$ for $j>k$, so
\[
 E_{k-1}(t_k)=A_k^2+\sum_{j\ge k}a^{j-k+1}u_j(t_k)^2
 \le A_k^2+\frac{a}{1-a}.
\]
For $t_k\le t\le t_{k+1}$, we have
$a u_k(t)^2\le E_{k-1}(t)\le E_{k-1}(t_k)$.
Thus \eqref{action} implies, for sufficiently large $k$ in this case,
\[
 \left(\frac{L_k}{t_{k+1}-t_k}\right)^2
 \le \sup_{t_k\le t\le t_{k+1}} u_k(t)^2
 \le a^{-1}A_k^2+\frac{1}{1-a}.
\]
Since $A_k>0$, this estimate and \eqref{amplitude-positive} give
$A_k\to\infty$ along the full sequence.
\end{proof}

The action of shell $k$ tends to infinity by \eqref{action}.
The next lemma implies a uniform upper estimate for the same integral
when the flux into shells $k-1$ and higher is nonpositive and
$u_{k-1}$ stays positive. We use this estimate on the whole interval
$[t_k,t_{k+1}]$ in Lemma~\ref{dichotomy} and on a subinterval in
Lemma~\ref{transfer1} (see also Figure~\ref{fig:angle-area}).

\begin{Lemma}\label{angle-estimate}
For $k\ge2$, let $u_{k-1},u_k\in C^1([\tau_0,\tau_1])$
and $u_{k-2},u_{k+1}\in C([\tau_0,\tau_1])$ satisfy
\[
 u_{k-1}'=u_{k-2}u_{k-1}-a u_k^2,\qquad
 u_k'=u_{k-1}u_k-a u_{k+1}^2.
\]
If $u_{k-2}\le0$, $u_{k-1}>0$, $u_k\ge\tfrac12$, and
$\lvert u_{k+1}\rvert\le1$ throughout $[\tau_0,\tau_1]$, then
\begin{equation}\label{angle-action}
 \int_{\tau_0}^{\tau_1}u_k(t)\,dt
 \le \frac{\pi}{2\sqrt a}+\sqrt a\,(\tau_1-\tau_0).
\end{equation}
\end{Lemma}

\begin{proof}
Let $\vartheta=\arctan(\sqrt a\,u_k/u_{k-1})$ be the polar angle
of $(u_{k-1},\sqrt a\,u_k)$. By hypothesis, the vector lies in
the first quadrant, so $0<\vartheta<\pi/2$. Differentiating, we find
\[
\begin{aligned}
\vartheta'
 &=\frac{\sqrt a\,(u_{k-1}u_k'-u_k u_{k-1}')}{u_{k-1}^2+a u_k^2}
 =\sqrt a\,u_k
   -\frac{\sqrt a\,u_{k-2}u_{k-1}u_k}{u_{k-1}^2+a u_k^2}
   -\frac{a\sqrt a\,u_{k-1}u_{k+1}^2}{u_{k-1}^2+a u_k^2}.
\end{aligned}
\]
The middle term on the right is nonnegative because $u_{k-2}\le0$.
For the last term use $u_{k-1}^2+a u_k^2\ge2\sqrt a\,u_{k-1}u_k$
to obtain
\[
0\le\frac{a\sqrt a\,u_{k-1}u_{k+1}^2}{u_{k-1}^2+a u_k^2}
\le\frac{a u_{k+1}^2}{2u_k}\le a.
\]
Thus $\vartheta'\ge\sqrt a\,u_k-a$. Integrating and using the range
of $\vartheta$, we obtain
\[
\begin{aligned}
\int_{\tau_0}^{\tau_1}u_k(t)\,dt
 &\le\frac{\vartheta(\tau_1)-\vartheta(\tau_0)}{\sqrt a}
     +\sqrt a\,(\tau_1-\tau_0) \le\frac{\pi}{2\sqrt a}+\sqrt a\,(\tau_1-\tau_0).
\end{aligned}
\qedhere
\]
\end{proof}

In the proof of their Lemma~5.1, Kiselev and Zlato\v{s}
\cite{KiselevZlatos2005} propagate a sign condition at
intermediate times defined by integrals of order $j$. The angle
estimate allows us to propagate nonpositivity directly from one
first hitting time to the next. For this step, $L_k\to\infty$
suffices.

\Needspace{10\baselineskip}
\begin{Lemma}\label{dichotomy}
For sufficiently large $k$, we have
\[
 u_{k-2}(t_k)\le0\quad\to\quad u_{k-1}(t_{k+1})\le0 .
\]
Consequently, one of the following alternatives holds.
\begin{align}
 u_{k-2}(t_k)&\le0\qquad\text{for sufficiently large } k ,
 \label{nonpositive-case}\\
 u_{k-2}(t_k)&>0\qquad\text{for sufficiently large } k .
 \label{positive-case}
\end{align}
\end{Lemma}

\begin{proof}
By Lemma~\ref{activation}, choose $K$ so that for every $k\ge K$,
\[
 t_{k+1}-t_k\le\min\{1,(2a)^{-1}\},\qquad
 L_k>\frac{\pi}{2\sqrt a}+\sqrt a .
\]
Suppose $u_{k-2}(t_k)\le0$ and $u_{k-1}(t_{k+1})>0$ for some
$k\ge K$. By \eqref{sign}, $u_{k-2}\le0$ and $u_{k-1}>0$ throughout
$[t_k,t_{k+1}]$. Also $u_k>0$ and $0<u_{k+1}\le1$ by \eqref{tail}.
Consequently
\[
 u_k'\ge-a,\qquad u_k(t)\ge1-a(t-t_k)\ge\tfrac12,
 \qquad t_k\le t\le t_{k+1} .
\]
Applying Lemma~\ref{angle-estimate} on $[t_k,t_{k+1}]$ and using \eqref{action}, we obtain
\[
\begin{aligned}
L_k\le \int_{t_k}^{t_{k+1}}u_k(t)\,dt
 &\le \frac{\pi}{2\sqrt a}+\sqrt a\,(t_{k+1}-t_k)
 \le \frac{\pi}{2\sqrt a}+\sqrt a<L_k.
\end{aligned}
\]
This contradiction proves the implication for every $k\ge K$.
If $u_{k-2}(t_k)\le0$ for some $k\ge K$, induction yields
\eqref{nonpositive-case}. Otherwise \eqref{positive-case} holds.
\end{proof}

\FloatBarrier
\section{Suppression of transfer to the next shell}\label{sec:nonpositive}

We first rule out \eqref{nonpositive-case}. A large positive $u_k$
can drive rapid growth of $u_{k+1}$, but it also contributes the
term $-a u_k^2$ to $u_{k-1}'$. When $u_{k-1}\le0$, the resulting
damping can force $u_k$ to decay before the higher shells grow
appreciably. 

\begin{Lemma}\label{attenuation}
Let $u$ be a maximal forward $c_0$ solution of \eqref{normalized}.
Fix $C\ge1$ and $0<\theta<1$. Set
\[
 D=\frac1C+\frac{C}{a\theta^2}\log\frac1\theta,\qquad
 \delta=\frac{\theta}{4}e^{-D}.
\]
Let $k\ge3$ and suppose that at some time $0\le t_0<T_*$ we have
\[
 u_k(t_0)>0,\qquad u_{k-1}(t_0)\le0,\qquad u_{k-3}(t_0)\le0,
\]
and
\begin{equation}\label{attenuation-assumptions}
 \sum_{j\ge k-2}a^{j-k}u_j(t_0)^2\le C^2 u_k(t_0)^2,\qquad
 \sup_{j>k}|u_j(t_0)|\le\delta u_k(t_0).
\end{equation}
Then the next shell satisfies
\begin{equation}\label{attenuation-conclusion}
 |u_{k+1}(t)|\le\frac{\theta\,u_k(t_0)}{\sqrt{a(1-a)}},
 \qquad t_0\le t<T_*.
\end{equation}
\end{Lemma}

\begin{proof}
By quadratic homogeneity the map
\[
 t\longmapsto\frac{1}{u_k(t_0)}
 u\left(t_0+\frac{t}{u_k(t_0)}\right),
 \qquad 0\le t<u_k(t_0)(T_*-t_0),
\]
solves \eqref{normalized}. By the inverse change of variables, any
extension of this solution would extend the original one. Since the
rescaling preserves signs and both estimates in
\eqref{attenuation-assumptions}, we may assume $t_0=0$ and $u_k(0)=1$.
We retain the notation $u$ and $T_*$ for the rescaled solution and
its lifespan, and set $U^2=\sum_{j\ge1}a^j u_j(0)^2$.
We first control the higher shells until $u_k$ decreases to
$\theta$. From then on, we use the monotonicity of $E_k$.

Next we show control of the higher shells.
Set $y(t)=\sup_{j>k}|u_j(t)|$.
The signs $u_{k-1}\le0$ and $u_{k-3}\le0$ persist by \eqref{sign},
with $u_{k-3}=u_0=0$ if $k=3$. Thus $E_{k-2}'\le0$ and
\[
 u_{k-2}(t)^2\le E_{k-2}(0)
 =a^2\sum_{j\ge k-2}a^{j-k}u_j(0)^2\le a^2C^2 .
\]
In particular, $|u_{k-2}(t)|\le C$. It follows from
\eqref{sign} that
\[
 u_k(t)\le\exp\left(\int_0^t u_{k-1}(s)\,ds\right)\le1.
\]

We have $y(0)\le\delta$ and
$|y(t)-y(s)|\le\norm{u(t)-u(s)}_\infty$, so $y$ is continuous.
Each $|u_j|$ is locally absolutely continuous. Almost everywhere,
\[
\begin{aligned}
 (|u_{k+1}|)' &\le u_k |u_{k+1}|+a u_{k+2}^2\le y+a y^2,\\
 (|u_j|)' &\le |u_{j-1}||u_j|+a u_{j+1}^2\le(1+a)y^2,\qquad j\ge k+2.
\end{aligned}
\]
We integrate these inequalities for each shell before taking the
supremum. This implies
\[
 y(t)\le\delta+\int_0^t\bigl(y(s)+(1+a)y(s)^2\bigr)\,ds .
\]
We compare $y$ with the solution of the corresponding scalar
equation,
\[
 z'=z+(1+a)z^2,\qquad z(0)=\delta,\qquad
 z(t)=\frac{\delta e^t}{1-(1+a)\delta(e^t-1)}.
\]
For $0\le t\le D$ the numerator is at most $\delta e^D=\theta/4$,
and the denominator is greater than
$1-(1+a)\theta/4>1/2$. The right-hand side $z+(1+a)z^2$ is increasing
for $z\ge0$, so scalar comparison yields
\begin{equation}\label{logistic}
 y(t)\le\frac{\delta e^t}{1-(1+a)\delta(e^t-1)}\le\theta,
 \qquad 0\le t<T_*,\quad t\le D.
\end{equation}

We must still check that the rescaled solution exists through time
$D$. If $T_*\le D$, we apply the estimates
\eqref{coordinate} and \eqref{logistic} to the first $k$ shells and
the remaining shells, respectively, to obtain
\[
 \sup_{0\le t<T_*}\norm{u(t)}_\infty
 \le\max\{U\lambda^k,\theta\}<\infty .
\]
This contradicts the continuation criterion. Hence $T_*>D$. The
estimate used for continuation may depend on $k$, but $D$ and $\delta$
depend only on $a,C,\theta$.

We proceed to show decay of $u_k$.
Suppose that $u_k>\theta$ throughout $[0,D]$. To estimate the
damping in the equation for $u_k$, set $h=-u_{k-1}\ge0$.
Since $|u_{k-2}|\le C$, we have
\[
\begin{aligned}
 h'&=u_{k-2}h+a u_k^2\ge-Ch+a\theta^2,\\
 (e^{Ct}h(t))'&\ge a\theta^2 e^{Ct},\\
 h(t)&\ge e^{-Ct}h(0)+a\theta^2\int_0^t e^{-C(t-s)}\,ds
 \ge\frac{a\theta^2}{C}(1-e^{-Ct}).
\end{aligned}
\]
At the same time,
\[
 -(\log u_k)'=-\frac{u_{k-1}u_k-a u_{k+1}^2}{u_k}
 =h+\frac{a u_{k+1}^2}{u_k}\ge h.
\]
Applying $u_k(0)=1$ yields
\[
\begin{aligned}
 -\log u_k(D)
 &\ge\frac{a\theta^2}{C}\int_0^D(1-e^{-Ct})\,dt\\
& =\frac{a\theta^2 D}{C}-\frac{a\theta^2}{C^2}(1-e^{-CD})\\
& =\log\frac1\theta+\frac{a\theta^2}{C^2}e^{-CD}>\log\frac1\theta.
\end{aligned}
\]
This contradicts $u_k(D)>\theta$. Since $u_k(0)=1$, there is a
first time $\tau\in(0,D]$ at which $u_k(\tau)=\theta$.

Next we show the estimate for later times.
For $0\le t\le\tau$, \eqref{logistic} implies
$|u_{k+1}(t)|\le y(t)\le\theta$. For $\tau\le t<T_*$ the sign of
$u_{k-1}$ implies $E_k'\le0$. Hence
\[
\begin{aligned}
 a u_{k+1}(t)^2&\le E_k(t)\le E_k(\tau)
 \le u_k(\tau)^2+y(\tau)^2\sum_{n=1}^\infty a^n
 \le\frac{\theta^2}{1-a}.
\end{aligned}
\]
As $a(1-a)<1$, the estimate $|u_{k+1}|\le\theta/\sqrt{a(1-a)}$
holds on both intervals. Restoring the original time and multiplying
by $u_k(t_0)$ implies \eqref{attenuation-conclusion}.
\end{proof}

\begin{Proposition}\label{nonpositive}
No $c_0$ solution with finite maximal forward lifespan can satisfy
\eqref{nonpositive-case}.
\end{Proposition}

\begin{figure}[!htbp]
\centering
\includegraphics[width=\linewidth]{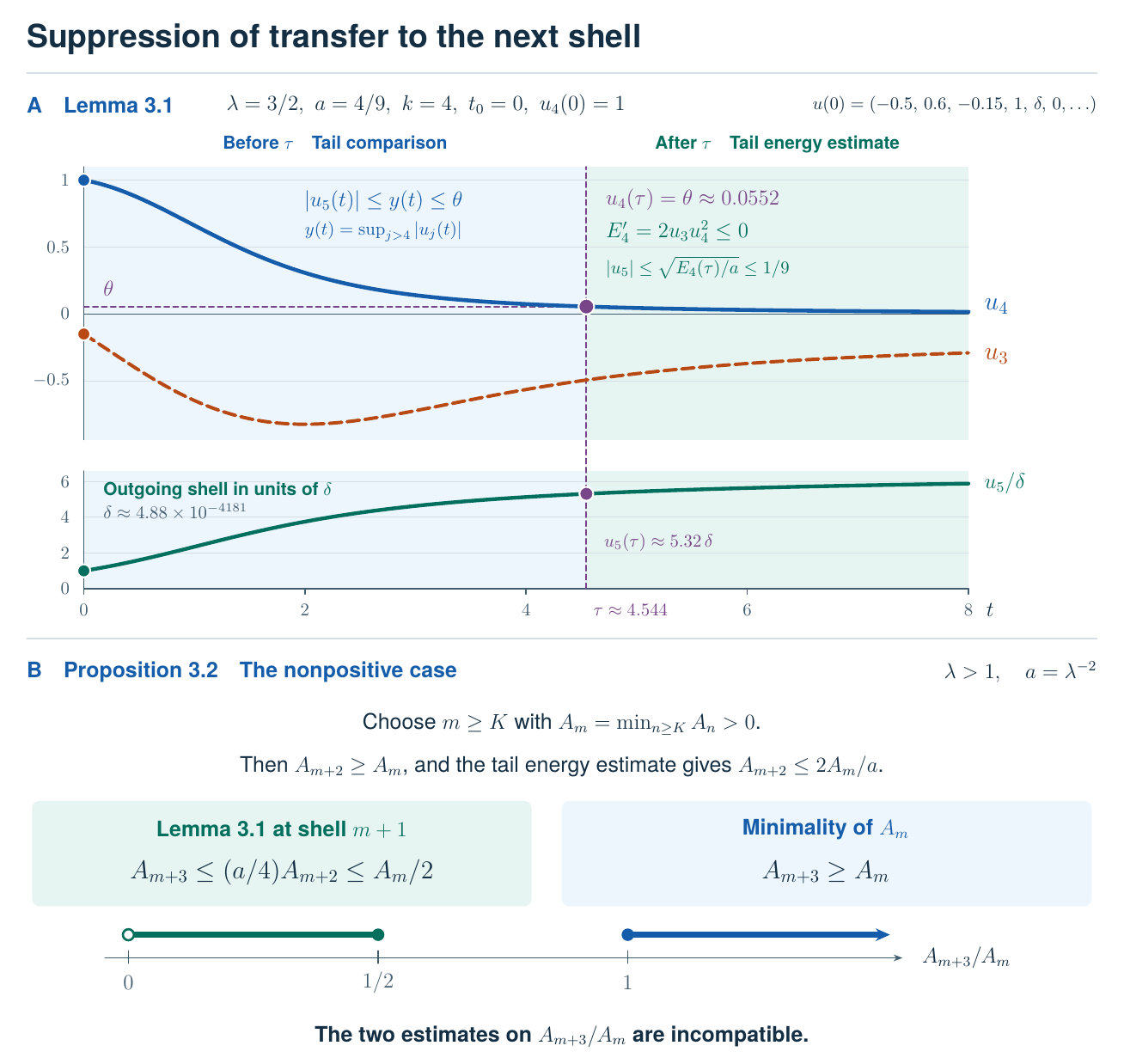}
\caption{Attenuation and its use in Proposition~\ref{nonpositive}.
In panel~A, $k=4$, $\lambda=3/2$, and $u_4(0)=1$. We choose $C$
and $\theta$ as in the proof and plot $u_5/\delta$ to make the
growth of $u_5$ visible. The comparison estimate up to $\tau$ and
the monotonicity of $E_4$ thereafter give $|u_5|\le1/9$. Panel~B
shows how the two estimates imply $A_{m+3}\le A_m/2$, contradicting
the minimality of $A_m$.}
\label{fig:attenuation}
\end{figure}

\begin{proof}
Suppose \eqref{nonpositive-case} holds. We will show that if
$A_m=\min_{n\ge K}A_n$ for $K$ sufficiently large, then
$A_{m+3}\le A_m/2$ (see Figure~\ref{fig:attenuation}).

In Lemma~\ref{attenuation} take
\[
 C=\frac2a,\qquad \theta=\frac{a^{3/2}\sqrt{1-a}}{4},
 \qquad \frac{\theta}{\sqrt{a(1-a)}}=\frac a4 .
\]
Then $\delta>0$ depends only on $a$. For sufficiently large
$n$ we have $u_n(t_n)=1$ and $0<u_j(t_n)<1$ for $j>n$, so
\[
 E_{n-1}(t_n)\le A_n^2+\frac{a}{1-a}.
\]
Since $A_n\to\infty$, we can choose $K$ so that the conclusions of
Lemma~\ref{activation}, \eqref{nonpositive-case}, and the estimates
\[
 E_{n-1}(t_n)\le4A_n^2,\qquad \delta A_n\ge1
\]
hold for every $n\ge K$.

Choose $m\ge K$ with $A_m=\min_{n\ge K}A_n$. The minimum exists
since $A_n\to\infty$. Set $s=t_{m+2}$, so $u_{m+1}(s)=A_{m+2}\ge A_m>0$.
Since $u_{m-2}(t_m)\le0$, \eqref{sign} and \eqref{flux} imply that
$E_{m-1}$ is nonincreasing after $t_m$. Retaining only the term for
shell $m+1$ in $E_{m-1}(s)$ we obtain
\begin{equation}\label{two-step}
 a^2 A_{m+2}^2\le E_{m-1}(s)\le E_{m-1}(t_m)\le4A_m^2,
 \qquad A_{m+2}\le 2A_m/a.
\end{equation}

We apply Lemma~\ref{attenuation} with $k=m+1$ and $t_0=s$.
By \eqref{nonpositive-case} at $m+2$, $u_m(s)\le0$. By persistence
of signs, $u_{m-2}(s)\le0$ as well. From \eqref{two-step} and
minimality we obtain
\[
 \sum_{j\ge k-2}a^{j-k}u_j(s)^2
 =a^{-2}E_{m-1}(s)\le (2A_m/a)^2\le C^2 A_{m+2}^2.
\]
Also, $\sup_{j>k}|u_j(s)|=u_{m+2}(s)=1\le\delta A_{m+2}$ by the
choice of $K$. Thus both estimates in \eqref{attenuation-assumptions}
hold. Applying \eqref{attenuation-conclusion} at $t_{m+3}$ we obtain
\[
 A_{m+3}=u_{m+2}(t_{m+3})
 \le\frac{\theta A_{m+2}}{\sqrt{a(1-a)}}
 =\frac a4 A_{m+2}\le\frac12 A_m.
\]
This contradicts $A_{m+3}\ge A_m>0$.
\end{proof}

\FloatBarrier

\section{Transfer in the positive case}\label{sec:positive}

We now consider \eqref{positive-case}. For large $k$, we show
that $X_k$ reaches $X_{k-1}(t_k)$ before $t_{k+1}$. In the normalized
variables, the corresponding level is $\lambda A_k$, since
\[
 u_k(t)=\frac{A_k}{\sqrt a}=\lambda A_k
 \quad\Longleftrightarrow\quad X_k(t)=X_{k-1}(t_k).
\]
The action of shell $k$ up to the time of transfer is bounded
independently of $k$. Thus, by \eqref{action}, the action after
transfer must tend to infinity.

\begin{figure}[!htbp]
\centering
\includegraphics[width=\linewidth]{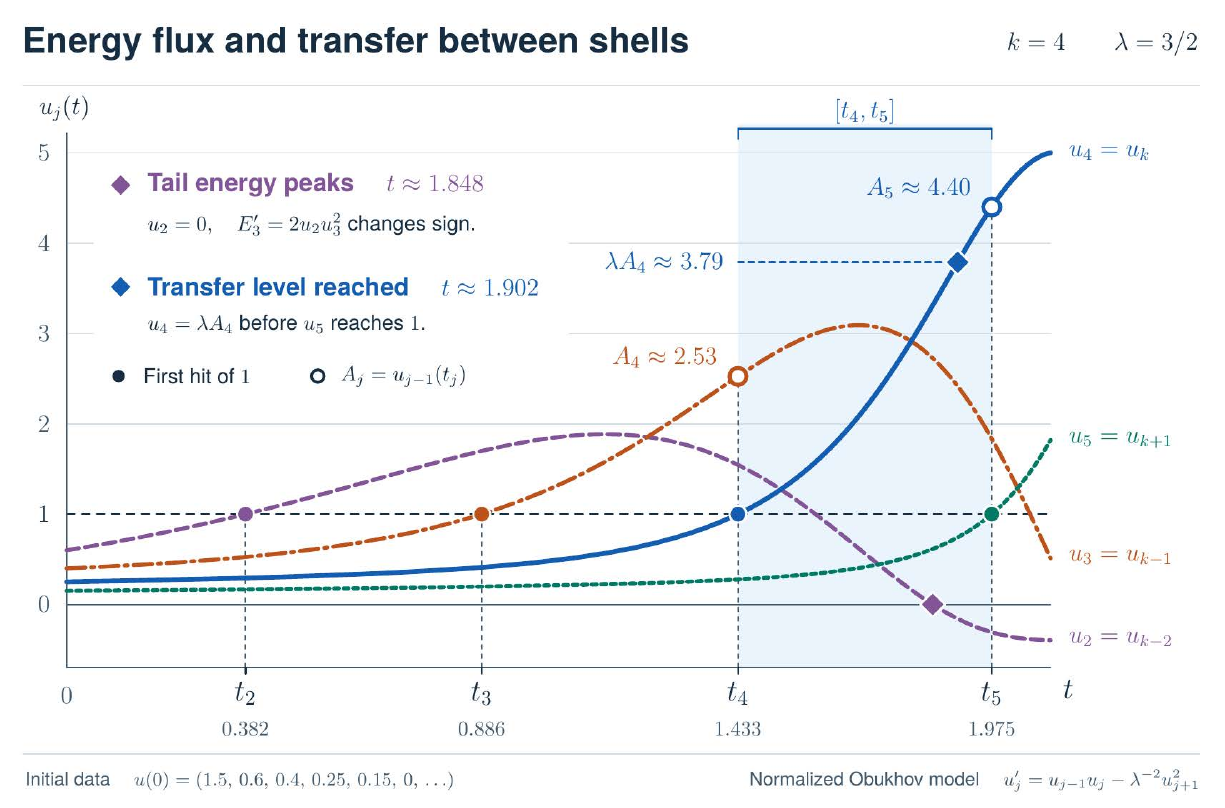}
\caption{Transfer between shells for $\lambda=3/2$ and $k=4$.
The filled circles mark the first times $t_j$ at which $u_j=1$,
and the open circles mark $A_4$ and $A_5$. At the purple diamond,
$u_2$ vanishes and $E_3'=2u_2u_3^2$ changes sign. At the blue
diamond, $u_4$ reaches $\lambda A_4$ while $u_5$ is still below $1$.}
\label{fig:shell-transfer}
\end{figure}

\begin{figure}[!htbp]
\centering
\includegraphics[width=\linewidth]{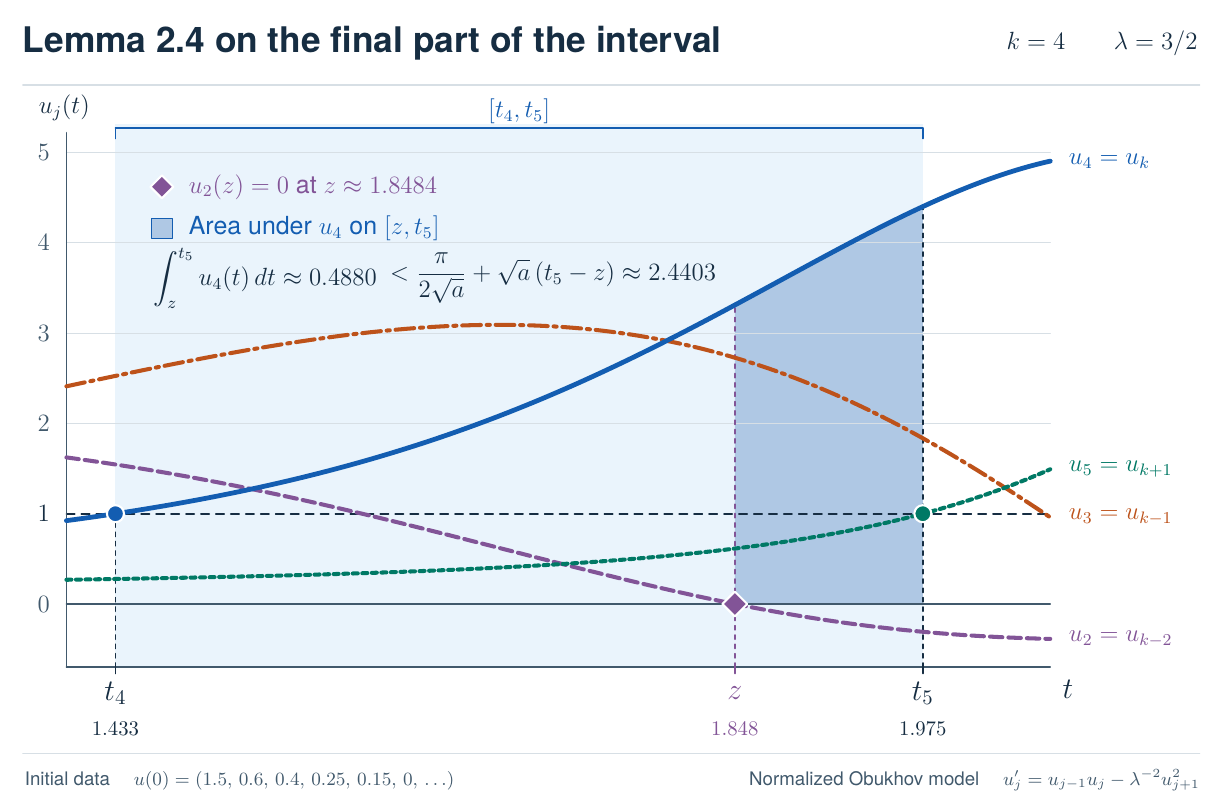}
\caption{The interval $[t_4,t_5]$ in Figure~\ref{fig:shell-transfer}.
The darker shaded area is the action of shell $4$ after $u_2$ changes
sign. With $a=4/9$, the right-hand side of the estimate \eqref{angle-action} is approximately
$2.4403$, compared with the computed area $0.4880$.}
\label{fig:angle-area}
\end{figure}

Figures~\ref{fig:shell-transfer} and~\ref{fig:angle-area} illustrate
the transfer level and the angle estimate for the initial data
\[
 u(0)=(1.5,\,0.6,\,0.4,\,0.25,\,0.15,\,0,\,\ldots).
\]
Since $u_j$ remains zero for $j\ge6$, we integrated only the first
five equations, using the fourth-order Runge--Kutta method with
time step $1/32000$. In this example $u_2$ changes sign at
$z\approx1.8484$, \emph{before} $u_4$ reaches $\lambda A_4$ at
$t\approx1.9018$. On $[z,t_5]$ we observe $u_2\le0$, $u_3>0$,
$u_4\ge1/2$, and $0<u_5\le1$, as in Lemma~\ref{angle-estimate}.
Since $u_6\equiv0$, we have $(\log u_5)'=u_4$ and hence
\[
 \int_z^{t_5}u_4(t)\,dt=-\log u_5(z)\approx0.4880 .
\]

\FloatBarrier
We now return to the hypothetical cascade with $T<\infty$ and
$L_k\to\infty$. For sufficiently large $k$, we will show that
$u_k$ reaches $\lambda A_k$ while $u_{k-2}$ is still positive.
The angle estimate ensures that $u_{k-2}$ remains positive until
the action of shell $k$ reaches $L_k/2$, half the lower estimate in
\eqref{action}. We then use the energy of the pair to show that
transfer occurs strictly before this time.

\begin{Lemma}\label{transfer1}
Assume \eqref{positive-case}. For sufficiently large $k$, we have
\begin{equation}\label{transfer2}
 A_{k+1}\ge a^{-1/2}A_k-a(t_{k+1}-t_k).
\end{equation}
More precisely, the accumulated action
\[
 J_k(t)=\int_{t_k}^t u_k(\xi)\,d\xi,\qquad t_k\le t\le t_{k+1},
\]
reaches $L_k/2$ at a unique time $\sigma_k\in(t_k,t_{k+1})$.
The first time $q_k$ at which $u_k$ reaches $A_k/\sqrt a$ lies in
$(t_k,\sigma_k)$ and satisfies
\begin{equation}\label{target}
 u_k(q_k)=a^{-1/2}A_k,\qquad J_k(q_k)\le\pi/\sqrt a.
\end{equation}
\end{Lemma}

\begin{proof}
By Lemmas~\ref{activation} and~\ref{amplitude}, $t_{k+1}-t_k\to0$,
while $A_k$ and $L_k$ both tend to infinity. Choose $K$ so large
that \eqref{positive-case} holds and
\[
 \begin{gathered}
 a(t_{k+1}-t_k)\le\tfrac12,\qquad
 A_k>\sqrt a,\qquad \frac{L_k}{2}>\frac{\pi}{\sqrt a},\\
 a^2 e^{-L_k}\le\frac a2,\qquad
 a e^{-L_k}\le\frac14\sqrt{\frac a2}
 \end{gathered}
\]
for every $k\ge K$. The thresholds depend only on $a$, while $K$
may also depend on the solution. Fix such a $k$. Applying \eqref{positive-case} at $k+1$ yields
$u_{k-1}(t_{k+1})>0$. By \eqref{sign} and \eqref{tail}, throughout
$[t_k,t_{k+1}]$ we have $u_{k-1}>0$, $u_k>0$, and $0<u_{k+1}\le1$.
In particular,
\[
 u_k'\ge-a,\qquad u_k(t)\ge1-a(t-t_k)\ge\tfrac12 .
\]
Thus $J_k$ is strictly increasing, with $J_k(t_k)=0$ and
$J_k(t_{k+1})\ge L_k$ by \eqref{action}. This proves the existence
and uniqueness of $\sigma_k$.

\emph{The sign of the incoming flux.}
If $u_{k-2}(\sigma_k)\le0$, then $u_{k-2}\le0$ on
$[\sigma_k,t_{k+1}]$. Lemma~\ref{angle-estimate} on this interval
would give
\[
 \begin{aligned}
 \frac{L_k}{2}
 &\le J_k(t_{k+1})-J_k(\sigma_k)\\
 &\le\frac{\pi}{2\sqrt a}+\sqrt a\,(t_{k+1}-\sigma_k)
 \le\frac{\pi+1}{2\sqrt a}<\frac{\pi}{\sqrt a}<\frac{L_k}{2}.
 \end{aligned}
\]
Therefore $u_{k-2}(\sigma_k)>0$, and by \eqref{sign} we have
$u_{k-2}>0$ on $[t_k,\sigma_k]$.

\emph{Energy of the pair.}
We first estimate the loss of energy to shell $k+1$. On
$[t_k,\sigma_k]$, the inequality $u_{k+1}'\le u_k u_{k+1}$ and
\eqref{action} give
\[
 0<u_{k+1}(t)\le u_{k+1}(t_k)e^{J_k(t)}
 \le e^{J_k(t)-L_k}\le e^{-L_k/2}.
\]
Let $P=u_{k-1}^2+a u_k^2$. Taking $m=k-1$ and $n=k$ in
\eqref{block-flux}, we obtain
\[
 P'=2u_{k-2}u_{k-1}^2-2a^2u_k u_{k+1}^2,\qquad
 P(t_k)=A_k^2+a .
\]
The incoming flux is positive up to $\sigma_k$. For the outgoing flux, we retain the dependence on $J_k(t)$ in the estimate
for $u_{k+1}$ and use $(e^{2J_k})'=2u_k e^{2J_k}$. For $t_k\le t\le\sigma_k$,
\begin{equation}\label{pair}
 \begin{aligned}
 P(t)&\ge A_k^2+a
       -2a^2 e^{-2L_k}\int_{t_k}^t u_k(\xi)e^{2J_k(\xi)}\,d\xi\\
     &=A_k^2+a-a^2e^{-2L_k}\bigl(e^{2J_k(t)}-1\bigr)\\
     &\ge A_k^2+a-a^2e^{-L_k}\ge A_k^2+a/2 .
 \end{aligned}
\end{equation}

\emph{Reaching the transfer level.}
Define
\[
 q_k=\inf\{t\in[t_k,\sigma_k]:u_k(t)=A_k/\sqrt a\},
 \qquad \inf\varnothing=\infty .
\]
Since $u_k(t_k)=1<A_k/\sqrt a$, continuity and the lower estimate
for $u_k$ give $1/2\le u_k(t)\le A_k/\sqrt a$ for
$t_k\le t\le\min\{q_k,\sigma_k\}$. The extra term $a/2$ in
\eqref{pair} keeps $u_{k-1}$ bounded away from zero even at the
transfer level. Indeed, on this interval,
\[
 u_{k-1}(t)\ge\sqrt{A_k^2+a/2-a u_k(t)^2}\ge\sqrt{a/2}.
\]
Consequently
\[
 a u_{k+1}^2\le a e^{-L_k}\le\tfrac14\sqrt{a/2}
              \le\tfrac12 u_{k-1}u_k,\qquad
 u_k'\ge\tfrac12 u_{k-1}u_k>0 .
\]
Since $u_k$ is strictly increasing, we can change variables to
$x=u_k(\xi)$ and obtain
\[
\begin{aligned}
 J_k(t)&=\int_{t_k}^t u_k(\xi)\,d\xi
 \le 2\int_{t_k}^t \frac{u_k'(\xi)}{u_{k-1}(\xi)}\,d\xi\\[3pt]
 &\le 2\int_{t_k}^t \frac{u_k'(\xi)}{\sqrt{A_k^2+a/2-a u_k(\xi)^2}}\,d\xi\\[3pt]
 &=2\int_1^{u_k(t)}\frac{dx}{\sqrt{A_k^2+a/2-a x^2}}\\[3pt]
 &=\frac{2}{\sqrt a}\left[\arcsin\frac{\sqrt a\,x}{\sqrt{A_k^2+a/2}}\right]_1^{u_k(t)}
 \le\frac{\pi}{\sqrt a}.
\end{aligned}
\]
If $q_k\ge\sigma_k$, the last estimate at $\sigma_k$ would give
$L_k/2\le\pi/\sqrt a$, contrary to our choice of $K$. Thus
$t_k<q_k<\sigma_k$, and taking $t=q_k$ proves \eqref{target}.

\emph{Loss after transfer.}
Since $u_{k-1}>0$ up to $t_{k+1}$, the estimate $u_k'\ge-a$ continues
to hold after $q_k$ even if $u_{k-2}$ changes sign. Hence
\begin{align*}
 A_{k+1}=u_k(t_{k+1}) &=u_k(q_k)+\int_{q_k}^{t_{k+1}}u_k'(t)\,dt\\[2pt]
 &\ge a^{-1/2}A_k-a(t_{k+1}-q_k)\\[2pt]
 &\ge a^{-1/2}A_k-a(t_{k+1}-t_k). \qedhere
\end{align*}
\end{proof}

\begin{Proposition}\label{positive}
No $c_0$ solution with finite maximal forward lifespan can satisfy
\eqref{positive-case}.
\end{Proposition}

\begin{proof}
Assume \eqref{positive-case}. By Lemma~\ref{transfer1}, the action
up to $q_k$ is at most $\pi/\sqrt a$, whereas the total action is
at least $L_k\to\infty$. The remaining action must therefore tend
to infinity. We will obtain a uniform upper estimate for it by
iterating \eqref{transfer2} and controlling $u_k$ after transfer.

\emph{A lower estimate after transfer.}
Set $d=aT/(\lambda-1)$. Since $t_{k+1}-t_k\le T$ and
$(\lambda-1)d=aT$, it follows from \eqref{transfer2} that
\[
 A_{k+1}-d\ge\lambda\bigl(A_k-d\bigr).
\]
By Lemma~\ref{amplitude} we may choose $K$ with $A_K>d$ so that
Lemma~\ref{transfer1} applies for $k\ge K$. Iterating from this
fixed index we infer
\[
 A_k-d\ge\lambda^{k-K}(A_K-d)=c\lambda^{k-1},
 \qquad c=\lambda^{1-K}(A_K-d)>0.
\]
At the transfer time, $u_k(q_k)=\lambda A_k$. Integrating
$u_k'\ge-a$ from $q_k$ yields
\[
 u_k(t)\ge \lambda A_k-aT\ge d+c\lambda^k,
 \qquad q_k\le t\le t_{k+1}.
\]

\emph{An upper estimate on the remaining action.}
On $[q_k,t_{k+1}]$, it follows from \eqref{coordinate} that
$u_{k-2}\le U\lambda^{k-2}=aU\lambda^k$. Since $u_k\ge c\lambda^k$,
we have $u_{k-2}\le \mu u_k$ with $\mu=aU/c$ independent of $k$.
Subtracting $\mu$ times the equation for $u_k$ from that for
$u_{k-1}$ and using $u_{k-1}>0$ and $0<u_{k+1}\le1$, we get
\[
\begin{aligned}
 (u_{k-1}-\mu u_k)'&=(u_{k-2}-\mu u_k)u_{k-1}-a u_k^2+\mu a u_{k+1}^2\\
 &\le -a u_k^2+\mu a.
\end{aligned}
\]
The lower estimate $u_k\ge c\lambda^k$ lets us control the action by
the integral of $u_k^2$. Integrating the last inequality and dropping
the nonpositive boundary terms $-u_{k-1}(t_{k+1})$ and $-\mu u_k(q_k)$,
we obtain
\[
 \begin{aligned}
 ac\lambda^k\int_{q_k}^{t_{k+1}}u_k(t)\,dt
 &\le a\int_{q_k}^{t_{k+1}}u_k(t)^2\,dt\\
 &\le u_{k-1}(q_k)+\mu u_k(t_{k+1})+\mu aT\\
 &\le (\sqrt a+\mu)U\lambda^k+\mu aT,
 \end{aligned}
\]
where the last step follows from \eqref{coordinate}. Dividing by
$ac\lambda^k$ we obtain a uniform estimate on the remaining action.
On the other hand, \eqref{action} and \eqref{target} give
\[
 \int_{q_k}^{t_{k+1}}u_k(t)\,dt
 =\int_{t_k}^{t_{k+1}}u_k(t)\,dt-J_k(q_k)
 \ge L_k-\frac{\pi}{\sqrt a}\to\infty . \qedhere
\]
\end{proof}
\FloatBarrier
\Needspace{9\baselineskip}
\section{Global regularity and weak--strong uniqueness}\label{sec:conclusions}

\subsection{Global solutions and persistence of critical regularity}
\begin{proof}[Proof of Theorem~\ref{main}]
Let $b_k=\lambda^k X_k^0$. By hypothesis $b\in c_0$.
If the maximal forward $c_0$ solution of \eqref{normalized} had
finite lifespan, Lemma~\ref{dichotomy} would imply either
\eqref{nonpositive-case} or \eqref{positive-case}.
Propositions~\ref{nonpositive} and~\ref{positive} exclude these
alternatives, respectively. Hence $u\in C^1([0,\infty);c_0)$.

To extend $u$ to negative times, let $v$ be the global forward
solution with $v(0)=-b$ and set $u(t)=-v(-t)$ for $t<0$. Since
$F(-z)=F(z)$, we have
\[
 u'(t)=v'(-t)=F(v(-t))=F(u(t)),\qquad t<0 .
\]
The two branches have the same value $b$ and the same derivative
$F(b)$ at zero. Hence $u\in C^1(\R;c_0)$, and uniqueness on $\R$
follows from local uniqueness.

The isometry $u\mapsto X=(\lambda^{-k}u_k)_{k\ge1}$ from $c_0$
onto $b^1_{2,\infty}$ takes \eqref{normalized} to \eqref{Obu}
and preserves differentiability and uniqueness. Applying \eqref{flux}
to the forward solutions with initial data $b$ and $-b$, we obtain
\[
 \norm{X(t)}_2^2=\sum_{k\ge1}a^k u_k(t)^2
 =\sum_{k\ge1}a^k b_k^2=\norm{X^0}_2^2,\qquad t\in\R .
\]
Finally, $\norm{X(t)}_{B^1_{2,\infty}}=\norm{u(t)}_\infty$ is
continuous and hence bounded on every compact interval.
\end{proof}

\begin{proof}[Proof of Corollary~\ref{finite-q}]
Set $b_k=\lambda^k X_k^0$. Since $b\in\ell^q\subset c_0$,
Theorem~\ref{main} implies $u\in C^1(\R;c_0)$. We will construct an
$\ell^q$ majorant for the amplitudes and their derivatives on each
compact time interval.

Fix $T>0$ and set $M_T=\max_{|t|\le T}\norm{u(t)}_\infty$. By time
translation, \eqref{flux} holds on $[-T,T]$, so
\[
 |E_k'(t)|=2|u_{k-1}(t)|u_k(t)^2\le2M_T E_k(t).
\]
Gr\"onwall's inequality in both time directions yields
$E_k(t)\le e^{2M_T|t|}E_k(0)$. Consequently
\[
 |u_k(t)|\le E_k(t)^{1/2}\le g_k,\qquad
 g_k=e^{M_T T}\left(\sum_{n\ge0}a^n|b_{k+n}|^2\right)^{1/2},
 \qquad |t|\le T .
\]

For $q\ge2$, the triangle inequality in $\ell^{q/2}$ implies
\[
 \norm{g}_q^2\le e^{2M_T T}
 \sum_{n\ge0}a^n\left(\sum_{k\ge1}|b_{k+n}|^q\right)^{2/q}
 \le\frac{e^{2M_T T}}{1-a}\norm{b}_q^2 .
\]
For $0<q<2$ we use subadditivity of $x\mapsto x^{q/2}$ on
$[0,\infty)$ to obtain
\[
 \norm{g}_q^q\le e^{qM_T T}
 \sum_{n\ge0}a^{nq/2}\sum_{k\ge1}|b_{k+n}|^q
 \le\frac{e^{qM_T T}}{1-a^{q/2}}\norm{b}_q^q .
\]
Thus $g\in\ell^q$ in both cases. Since every $u_k$ is continuous
and $|u_k(t)-u_k(s)|^q\le(2g_k)^q$ for $s,t\in[-T,T]$, we have $u\in C([-T,T];\ell^q)$.

To estimate the derivatives, note that
$g_k^2=e^{2M_T T}|b_k|^2+a g_{k+1}^2$. Hence
\[
 |F_k(u(t))|\le M_T(g_k+a g_{k+1})
              \le(1+\sqrt a)M_T g_k,\qquad |t|\le T .
\]
For $|t|<T$ and $0<|h|<T-|t|$, the scalar identity
\[
 \frac{u_k(t+h)-u_k(t)}h=\int_0^1 F_k(u(t+\tau h))\,d\tau
\]
implies the same estimate for the difference quotient. For each $k$,
$F_k(u(s))$ tends to $F_k(u(t))$ as $s\to t$, and so does the
difference quotient as $h\to0$. In both cases the $q$th power of
the error is bounded by the summable sequence
$[2(1+\sqrt a)M_T g_k]^q$. Hence we have
\[
 \lim_{s\to t}\norm{F(u(s))-F(u(t))}_q=0,\qquad
 \lim_{h\to0}\norm{\frac{u(t+h)-u(t)}h-F(u(t))}_q=0 .
\]
The argument applies also when $0<q<1$, since we use dominated
convergence only for the $q$th powers of the coordinatewise errors.
As $T$ was arbitrary, $u\in C^1(\R;\ell^q)$.

Returning to the original variables yields $X\in C^1(\R;B^1_{2,q})$.
Energy conservation follows from Theorem~\ref{main}. Uniqueness
follows from the same theorem and the embedding $\ell^q\hookrightarrow c_0$,
since $\norm{z}_\infty\le\norm{z}_q$ for $z\in\ell^q$.
For $q=2$ the inequality for $g$ gives the explicit estimate
\[
 \sup_{|t|\le T}\norm{X(t)}_{H^1}^2
 \le\frac{e^{2M_T T}}{1-a}\norm{X^0}_{H^1}^2 . \qedhere
\]
\end{proof}
\subsection{Bounded critical amplitudes}
\begin{proof}[Proof of Corollary~\ref{one-sided}]
Let $u$ be the maximal forward solution in $\ell^\infty$ with
initial data $b_k=\lambda^k X_k^0$. By hypothesis $b_k^+\to0$.
If $b_k>0$ for sufficiently large $k$, then $b_k=b_k^+$ for
those $k$, so $b\in c_0$. Global existence then follows from
Theorem~\ref{main} and local uniqueness in $\ell^\infty$.

Otherwise $b_j\le0$ for arbitrarily large $j$. Suppose that the
maximal forward lifespan $T$ is finite. Choose $J$ so large that
\[
 b_J\le0,\qquad e^T\sup_{j>J} b_j^+<1 .
\]
Sign persistence implies $u_J(t)\le0$ for $0\le t<T$. We now show by
induction that $u_j(t)\le1$ for every $j\ge J$ on this interval.
Indeed, if $u_{j-1}\le1$ on $[0,T)$ for some $j>J$, then
\eqref{sign} yields
\[
 u_j(t)\le b_j^+\exp\left(\int_0^t u_{j-1}(s)\,ds\right)
 \le e^t b_j^+<1 .
\]
Combining this estimate with \eqref{coordinate} for the first $J-1$
shells we obtain $M(t)\le\max\{1,U\lambda^{J-1}\}$ for $t<T$.
Thus \eqref{norm} gives a uniform estimate for $\norm{u(t)}_\infty$ up to $T$, contradicting
the continuation criterion. This proves global forward existence in
the second case as well.

Returning to $X_k=\lambda^{-k}u_k$ implies the claimed regularity and
uniqueness. Energy conservation follows from \eqref{flux}.
\end{proof}

\begin{proof}[Proof of Corollary~\ref{tail-limit}]
If $\ell\le0$, then $\lambda^k(X_k^0)^+=b_k^+\to\ell^+=0$, and
Corollary~\ref{one-sided} implies $T_*=\infty$.

Suppose now that $\ell>0$. We first show that the limit of $u_k(t)$
as $k\to\infty$ exists for every $t<T_*$. Let $c$ be the closed
subspace of $\ell^\infty$ consisting of convergent sequences, and
let $\mathcal L(z)=\lim_{k\to\infty}z_k$. Then $\mathcal L$ is a
bounded linear functional on $c$, and for every $z\in c$,
\[
 \lim_{k\to\infty}F_k(z)=
 \lim_{k\to\infty}(z_{k-1}z_k-a z_{k+1}^2)
 =(1-a)\mathcal L(z)^2 .
\]
Thus $F$ maps $c$ into itself and is locally Lipschitz there by
\eqref{local-bounds}. By uniqueness, the solution in $c$ agrees
with the solution $u$ in $\ell^\infty$ on their common interval
of existence. If the solution in $c$ had a shorter lifespan, it
would remain bounded up to its maximal time by continuity of $u$.
The continuation argument in the proof of
Lemma~\ref{high-shell-growth} applies in $c$ and rules this out.
Hence $u\in C^1([0,T_*);c)$.

Applying $\mathcal L$ to $u'=F(u)$ now we obtain the scalar equation
\[
 L'(t)=(1-a)L(t)^2,\qquad L(t)=\mathcal L(u(t)),\qquad L(0)=\ell .
\]
Since $L(t)\ge\ell>0$, we have
\[
 0<\frac1{L(t)}=\frac1\ell-(1-a)t,\qquad 0\le t<T_* .
\]
It follows that $T_*\le[(1-\lambda^{-2})\ell]^{-1}$.
\end{proof}
\subsection{Weak-strong uniqueness}
\begin{proof}[Proof of Theorem~\ref{energy-uniqueness}]
Weak continuity on $[0,T]$ and the uniform boundedness principle
give
\[
 B_X:=\sup_{0\le t\le T}\norm{X(t)}_2<\infty,\qquad
 B_Y:=\sup_{0\le t\le T}\norm{Y(t)}_2<\infty .
\]
Each shell coordinate is $C^1$. We work first with finite sums so
that the flux through the last shell remains explicit.

\emph{Energy conservation for $X$.}
The energy balance for the first $n$ shells reads
\[
 \frac12\frac{d}{dt}\sum_{k=1}^n X_k^2
 =-\lambda^n X_n X_{n+1}^2=:\Phi_n .
\]
For almost every $t$ we have
\[
 |\Phi_n(t)|\le K_X(t)|X_{n+1}(t)|^2\le B_X^2 K_X(t).
\]
Since $X_{n+1}(t)\to0$ and $K_X(t)<\infty$ almost everywhere,
we obtain $\norm{\Phi_n}_{L^1(0,T)}\to0$.
Integrating the balance and passing to the limit therefore yields
$\norm{X(t)}_2^2=\norm{X(0)}_2^2$ for every $t\in[0,T]$.

\emph{The cross term.}
Set $w=Y-X$ and $C_n(t)=\sum_{k=1}^n X_k(t)Y_k(t)$.
Differentiating $C_n$ and shifting the index in the incoming fluxes
by one, we obtain
\[
 \begin{aligned}
 -C_n'&=\sum_{k=1}^n\lambda^k
 (Y_k X_{k+1}^2+X_k Y_{k+1}^2)
 -\sum_{k=1}^{n-1}\lambda^k(X_k+Y_k)X_{k+1}Y_{k+1}.
 \end{aligned}
\]
For $k<n$ the summands combine by the identity
\[
 \begin{aligned}
 &Y_k X_{k+1}^2+X_k Y_{k+1}^2-(X_k+Y_k)X_{k+1}Y_{k+1}\\
 &\qquad=(X_k Y_{k+1}-Y_k X_{k+1})(Y_{k+1}-X_{k+1})\\
 &\qquad=X_k w_{k+1}^2-X_{k+1}w_k w_{k+1}.
 \end{aligned}
\]
Thus $-C_n'=\mathcal I_n+\mathcal R_n$, where
\[
 \begin{aligned}
 \mathcal I_n&=\sum_{k=1}^{n-1}\lambda^k
      (X_k w_{k+1}^2-X_{k+1}w_k w_{k+1}),\\
 \mathcal R_n&=\lambda^n(Y_n X_{n+1}^2+X_n Y_{n+1}^2).
 \end{aligned}
\]

\emph{The boundary term.}
We estimate both terms in $\mathcal R_n$ by placing the frequency
weight on a factor of $X$. Since $\lambda^n|X_{n+1}|\le\lambda^{-1}K_X$
and $\lambda^n|X_n|\le K_X$, we have almost everywhere
\[
 \begin{aligned}
 |\mathcal R_n|
 &\le K_X\bigl(\lambda^{-1}|Y_n X_{n+1}|+|Y_{n+1}|^2\bigr)\\
 &\le(\lambda^{-1}B_Y B_X+B_Y^2)K_X .
 \end{aligned}
\]
Since $X(t),Y(t)\in\ell^2$ for each $t$, the expression in
parentheses in the first line tends to zero as $n\to\infty$.
Therefore we have $\norm{\mathcal R_n}_{L^1(0,T)}\to0$.

\emph{Relative energy.}
The function $D(t)=\norm{w(t)}_2^2$ is measurable as the limit of
continuous partial sums and is bounded by $(B_X+B_Y)^2$.
By Cauchy--Schwarz,
\[
 \begin{aligned}
 |\mathcal I_n|
 &\le K_X\sum_{k=1}^{n-1}w_{k+1}^2
     +\lambda^{-1}K_X\sum_{k=1}^{n-1}|w_k w_{k+1}|\\
 &\le (1+\lambda^{-1})K_X D
 \end{aligned}
\]
almost everywhere. In particular, the right-hand side of this estimate is
integrable and independent of $n$.
Integrating the identity for $-C_n'$ yields
\[
 |C_n(t)-C_n(0)|
 \le (1+\lambda^{-1})\int_0^t K_X(s)D(s)\,ds
       +\norm{\mathcal R_n}_{L^1(0,T)} .
\]
By Cauchy--Schwarz, $C_n(t)\to C(t):=\langle X(t),Y(t)\rangle$
for each $t$. Letting $n\to\infty$, we obtain for every $t\in[0,T]$
\[
 |C(t)-C(0)|\le(1+\lambda^{-1})\int_0^t K_X(s)D(s)\,ds .
\]

Combining this estimate with the energy inequality for $Y$ and
energy conservation for $X$, we find
\[
 \begin{aligned}
 D(t)&=\norm{Y(t)}_2^2+\norm{X(t)}_2^2-2C(t)\\
 &\le D(0)+2\bigl(C(0)-C(t)\bigr)\\
 &\le D(0)+2(1+\lambda^{-1})\int_0^t K_X(s)D(s)\,ds .
 \end{aligned}
\]
Since $K_X\in L^1(0,T)$ and $D$ is bounded and measurable, the
integral form of Gr\"onwall's inequality yields
\[
 D(t)\le D(0)\exp\left(2(1+\lambda^{-1})\int_0^t K_X(s)\,ds\right),
 \qquad 0\le t\le T .
\]

Finally, for every $Z\in B^1_{2,\infty}$,
\[
 \norm{Z}_2^2\le\norm{Z}_{B^1_{2,\infty}}^2
 \sum_{k\ge1}\lambda^{-2k}
 =\frac{\norm{Z}_{B^1_{2,\infty}}^2}{\lambda^2-1}.
\]
Thus the solutions in Theorem~\ref{main} and Corollaries~\ref{finite-q}
and~\ref{one-sided} are continuous in $\ell^2$ and have
$K_X\in C([0,T])$. For any energy-admissible $Y$ with $Y(0)=X(0)$,
the estimate implies $D(t)=0$ on $[0,T]$.
\end{proof}

\section*{AI declaration}
ChatGPT 6.2 was used to generate numerical visualizations of trajectories of the dyadic model. These visualizations provide illustrative evidence of global regularity and offer insights into key mechanisms governing the model's dynamics. The figures in the manuscript were also generated with the assistance of ChatGPT 6.2.

\Needspace{25\baselineskip}
\bibliographystyle{plain}
\bibliography{references}

\end{document}